\documentclass[11pt,reqno]{amsart}
 \usepackage{todonotes}
\usepackage[T1]{fontenc}
\usepackage{lmodern,amsmath,amssymb,amsthm,mathtools,microtype}
\usepackage{booktabs,array,enumitem}
\usepackage[margin=1.02in]{geometry}
\usepackage{xcolor}
\usepackage[colorlinks=true,linkcolor=blue!40!black,citecolor=blue!40!black,
  urlcolor=blue!40!black]{hyperref}
\hypersetup{pdftitle={Finite affine systems for flag vectors of polytopes},
  pdfsubject={Undecidability for general polytopes and decidability for simplicial polytopes}}
\setlist[enumerate]{leftmargin=*,itemsep=4pt}
\newtheorem{theorem}{Theorem}[section]
\newtheorem{proposition}[theorem]{Proposition}
\newtheorem{problem}[theorem]{Problem}
\newtheorem{lemma}[theorem]{Lemma}
\newtheorem{corollary}[theorem]{Corollary}
\theoremstyle{definition}
\newtheorem{definition}[theorem]{Definition}
\theoremstyle{remark}

\newcommand{\Z}{\mathbb Z}

\newcommand{\R}{\mathbb R}

\newcommand{\fl}{\operatorname{fl}}
\newcommand{\conv}{\operatorname{conv}}

\newcommand{\rec}{\operatorname{rec}}
\newcommand{\join}{\mathbin{\star}}

\title[Finite affine systems for flag vectors]{Finite affine systems for flag vectors of polytopes}
\author[]{Eran Nevo}
\address[E. Nevo]
{Institute of Mathematics, Universidad de Valladolid,  47011 Valladolid, Spain \and Einstein Institute of Mathematics, Hebrew University, Jerusalem~91904, Israel.}
\email{nevo@math.huji.ac.il}

\date{December 2026}
\begin{document}
\begin{abstract}
For every fixed dimension \(D\ge177\), we prove that it is undecidable
whether a given finite system of affine integer equations in the flag
numbers is satisfied by a convex \(D\)-polytope. %
In contrast, feasibility of arbitrary finite
systems of affine equations and inequalities is decidable for simplicial
polytopes,
and likewise for simple polytopes.
The
proof of undecidability combines Kalai's convolution of flag linear forms, toric
\(g\)-nonnegativity, the \(g\)-theorem, and a  
universal
quadratic
Diophantine system due to Mishchenko and Treier to reduce from Hilbert's tenth problem.
\end{abstract}
\maketitle

\section{Introduction and main results}\label{sec:intro}

For a real convex \(D\)-polytope \(P\) and
\(S\subseteq\{0,\ldots,D-1\}\), let the flag number \(f_S(P)\) be the number of chains, w.r.t. containment, of nonempty proper faces of $P$ whose dimensions are precisely the elements of
\(S\), and let $ \fl(P)=(f_S(P))_{S\subseteq\{0,\ldots,D-1\}}$ be the \emph{flag vector} of $P$.
A finite list of affine relations among flag numbers specifies a possibly 
unbounded family of integer vectors. We ask whether this family contains
the flag vector of a convex polytope. 
Note that recognition of a single flag vector is decidable: its \emph{bounded} vertex coordinate bounds a finite search over candidate face lattices, and each resulting polytope realization problem is decidable over the reals~\cite{BPR}; see \cite[Section 1.2]{Nevo} for more details.
Throughout, all polytopes are real convex.

\begin{definition}\label{def:problem}
For a fixed \(D\), the \emph{finite affine-system problem for $D$-polytopes} has as input an
integer matrix \(M\) with \(2^D\) columns and finitely many rows, and an integer vector \(b\), both
encoded in binary. It asks whether
\begin{equation}\label{eq:input}
 \exists\,\text{a \(D\)-polytope }P\quad \text{such that }
 \quad M\fl(P)=b.
\end{equation}
\end{definition}
In the theorem
below
the number of equations in the affine systems
is even bounded by an absolute constant, independent of $D$.

\begin{theorem}[Finite-system undecidability]\label{thm:main}
For every fixed \(D\ge177\), the finite affine-system problem for convex
\(D\)-polytopes is undecidable. 

More strongly, there exist an integer
matrix \(M\) with at most \(79\) rows and fixed integer vectors \(b_0,e\),
where \(e\) has exactly one nonzero entry, such that the set
\begin{equation}\label{eq:fixedfamily}
 H_D=\{n\in\Z_{>0}:\exists P,\ \dim P=D,\
                   M\fl(P)=b_0+ne\}
\end{equation}
is undecidable.

\end{theorem}

Restricting from polytopes to simplicial polytopes, the behavior changes drastically:

\begin{theorem}[Simplicial and simple feasibility]\label{thm:simp}
There is an algorithm which, given \(D\) and a finite system of affine
rational
equations and inequalities in the flag numbers, decides whether
the system has a simplicial \(D\)-polytope flag vector as a solution.

The same
holds with simplicial replaced by simple.
\end{theorem}

We shall show that the particular systems constructed for Theorem~\ref{thm:main} have
no solution among flag vectors of simplicial polytopes.

\textbf{
Proof sketch of Theorem~\ref{thm:main}.}
We reduce from the undecidable Hilbert's tenth problem by encoding the explicit quadratic system of Mishchenko and Treier~\cite{MT} in a finite affine-system for  $D$-polytopes. To do so, we first make an equivalent quadratic system, with more variables and equations, where the variables are partitioned into two lists, of sizes 42 and 44, resp., such that each degree two monomial 
in the quadratic system 
is the product of one variable from each list.

Next, realize each such product of two variables by a convolution of two flag forms; again a flag form. This realization requires five additional equations on flag forms that allow us to isolate a  face of a polytope solution. These five equations use toric-$g$ forms; see Lemma~\ref{lem:selector}.

Last, sorting the entries of a positive integer solution vector in non-increasing order produces a $g$-vector of a polytope. This observation allows us to 
encode the original system as follows: 
for every pair of permutations $\pi=(\pi',\pi'')\in S_{42}\times S_{44}$ (so 42!44! pairs altogether), and every positive integer $n$, we construct a finite affine system of at most 79 equations; varying $\pi$ just reorders the variables in each of the two lists.  For each $\pi$ all its affine systems consist of the same fixed matrix and they differ only in one coordinate in the right-hand-side vector, according to the value of $n$.
Now, the system from~\cite{MT} that we use in Lemma~\ref{lem:universal} has a solution with parameter $n$ iff for some $(\pi,n)$ its system has a polytope solution. 
Thus, as $\pi$ belongs to a finite set, for some $\pi$ (we do not know which one!) its system, varying $n$, is undecidable; see Proposition~\ref{prop:reduction}. 

The condition $D\ge 177$ is an artifact of the proof. It comes from the number of variables in each list: the first 42-list requires $g_{43}>0$, hence an 86-dimensional distinguished face in a solution polytope $P$, and the 44-list similarly requires its face figure be of dimension at least $2\cdot45=90$; thus $D=\dim(P)\ge 1+86+90=177$.

\textbf{Relation to earlier work.}
Bayer and Billera determined for each $D$ the affine relations satisfied by
\emph{all} flag vectors of $D$-polytopes, with basis the generalized Dehn--Sommerville
relations \cite{BB}. Our problem asks whether an additional finite
collection of relations has \emph{some} polytopal solution.
A key tool in our proof of Theorem~\ref{thm:main} is Kalai's convolution of flag forms
\cite{Kalai}; see also Kalai, Kleinschmidt and Meisinger
\cite[\S\S1.6--1.9]{KKM}. Combined with Stanley's generalized \(h\)-vectors
\cite{StanleyToric} and Karu's hard Lefschetz theorem for 
polytopes \cite{Karu}, they provide the nonnegative flag forms we use to isolate
a face.

The arithmetic obstruction to decidability comes from the
Davis--Putnam--Robinson--Matiyasevich theorem, which  solves Hilbert's tenth problem 
\cite{DPR,Mat}, 
specifically 
from Jones's universal
Diophantine construction \cite{Jones} through the explicit quadratic
system of Mishchenko and Treier \cite[\S4, equations (8)--(57)]{MT}.
Reductions from Hilbert's tenth problem were used in various branches of mathematics, including reductions 
to problems in Combinatorics, e.g. Hatami-Norine~\cite{HN} for undecidability of linear inequalities in graph homomorphism densities; see also the earlier~\cite{IoannidisRamakrishnan} and later~\cite{BlekhermanRaymondWei}.
Pak and Soukup~\cite{PakSoukup} used a reduction from Jones’s universal Diophantine equations to a problem 
on congruences of the cogrowth sequence in certain nilpotent groups.
As with our Theorem~\ref{thm:simp} vs. Theorem~\ref{thm:main}, they show that the same problem becomes decidable for abelian groups.

The author studied recognition and complexity questions for face and flag
vectors in \cite{Nevo, Embedding, N-BalancedDraft}, where \cite[Problem 1.6]{Nevo} asks whether there exists an algorithm which decides if an input affine inequality holds for all flag vectors of $D$-polytopes, inspired by Hatami-Norine  \cite{HN}.
This problem is still open, and motivated the question considered here.

Sj\"oberg and Ziegler \cite{SZ} showed that $f$-vectors of simplicial $d$-polytopes ($d\ge 6)$
are \emph{not} semi-algebraic sets of lattice points. However, in this work we looked for a problem on $f$- or flag vectors that is "easy" (decidable) for simplicial polytopes and "hard" (undecidable) for general polytopes.

\textbf{Outline.}
In Section~\ref{sec:prelim} we review Kalai's convolution, the toric $g$-vector, Macaulay sequences and the quadratic system from~\cite{MT} which we will use.
Section~\ref{sec:selector} proves the key Face-isolation Lemma~\ref{lem:selector}. We prove
Theorem~\ref{thm:main} in Section~\ref{sec:undecidable} and Theorem~\ref{thm:simp}  in Section~\ref{sec:simplicial}. Section~\ref{sec:questions} concludes with related open problems, and, for completeness, the Appendix reproduces the system from~\cite{MT} used in Lemma~\ref{lem:universal}.

\section{
Preliminaries}\label{sec:prelim}
We recall facts we will use about Kalai's convolution~\cite{Kalai,KKM}, the toric $g$-vector, the $g$-theorem and the universal quadratic system
of Mishchenko and Treier
\cite{MT}.

\subsection{ Kalai's convolution.}
An \emph{integral flag form} in dimension \(d\) is a linear
combination of the coordinates of \((f_S)_{S\subseteq [0,d-1]}\) with integer coefficients, including \(f_\varnothing=1\),
thus affine constants are allowed. 
The face figure $P/F$ of a polytope $P$ at a face $F$ has face lattice isomorphic to the interval $[F,P]$, with its empty face corresponding to $F$.
If \(\dim P=D\) and \(\dim F=a\), then $P/F$ has dimension \(D-a-1\).

Suppose \(D=a+b+1\). If \(L\) and \(N\) are integral flag forms in dimensions
\(a\) and \(b\), respectively, their \emph{convolution} is defined by
\begin{equation}\label{eq:convolution}
 (L*N)(P):=\sum_{F<P,\ \dim F=a}L(F)N(P/F).
\end{equation}
Kalai's convolution is again an integral flag form \cite{Kalai,KKM}. On coordinate
forms this is the chain-counting identity
\begin{equation}\label{eq:conv-coordinates}
 f_S*f_T=f_{S\cup\{a\}\cup(a+1+T)},\qquad
 a+1+T:=\{a+1+t:t\in T\}.
\end{equation}

For \(d\ge2\), consider the integral flag form
\begin{equation}\label{eq:simplicialform}
 s_d:=f_{\{0,d-1\}}-d f_{d-1}.
\end{equation}
For a \(d\)-polytope \(Q\),
\[
 s_d(Q)=\sum_{H\text{ facet of }Q}\bigl(f_0(H)-d\bigr)\ge0.
\]
Equality holds if and only if every facet has \(d\) vertices, or
equivalently if and only if \(Q\) is simplicial.

\subsection{The toric-$g$ forms.}
Let \(g_\varnothing(t):=1\).
For a \(d\)-polytope \(Q\) define
\begin{equation}\label{eq:toric}
 h_Q(t)=\sum_{0\le i\le d}h_i(Q)t^i=\sum_{F<Q}g_F(t)(t-1)^{d-1-\dim F},\qquad
 g_Q(t)=%
 1+\sum_{1\le i\le
 \lfloor d/2\rfloor}(h_i(Q)-h_{i-1}(Q))t^i,
\end{equation}
where the summation over $F$ includes the empty face, \(\dim\varnothing=-1\).
Write
\(g_i(Q)=[t^i]g_Q(t)\). This convention agrees with the usual
\(h\)- and \(g\)-vectors when \(Q\) is simplicial. The defining recurrence (\ref{eq:toric})  shows that each \(g_i\) is an integral flag form, and \(g_Q(t)=1\) for a simplex. It also shows the first two of the following standard facts we shall use:
\begin{equation}\label{eq:g-facts}
 g_0(Q)=1,\qquad
 g_1(Q)=f_0(Q)-d-1\quad(d\ge2),\qquad
 g_i(Q)\in\Z_{\ge0}.
\end{equation}
The third fact, on nonnegativity, follows from Karu's hard Lefschetz for polytopes \cite{Karu}.

The \emph{join} \(A \join B\) of an $a$-polytope $A$ and a $b$-polytope $B$ is a $(a+b+1)$-polytope obtained by placing $A$ and $B$ in skew position and taking their convex hull:
$$A\join B:=\conv (A\times \{0\}\times \{-1\}\cup \{0\}\times B\times \{1\})\subset \R^a\times \R^b\times \R=\R^{a+b+1}.$$
The face figure $(A\join B)/A$ and the face $B$ have isomorphic face lattices.
The toric-$g$ polynomial behaves nicely w.r.t. join~\cite{Kalai}; see also \cite[Obs.2.1(a)]{BilleraNevo} for a detailed proof:
\begin{lemma}[Join identity]\label{lem:join}
For nonempty polytopes $A$ and $B$,
\[
 g_{A\join B}(t)=g_A(t)g_B(t).
\]
Consequently, if \(A\join B\) has even dimension \(2k\), then
\(g_{k}(A\join B)=0\).
\end{lemma}
\begin{proof}
If $\dim A + \dim B + 1 = 2k$, then $\deg(g_A g_B) \le \lfloor(\frac{\dim A}{2})\rfloor + \lfloor(\frac{\dim B}{2})\rfloor = k - 1$. Thus $g_k(A \star B) = 0$. 
\end{proof}

\subsection{The \texorpdfstring{\(g\)}{g}-theorem and positive decreasing sequences}

For an integer \(i\ge1\), the \(i\)-binomial expansion of 
a positive integer 
\(s\) exists and is unique:
\[
 s=\binom{a_i}{i}+\binom{a_{i-1}}{i-1}+\cdots+\binom{a_j}{j},
 \qquad a_i>a_{i-1}>\cdots>a_j\ge j\ge1.
\]
Its Macaulay
upper shadow function is defined
by
\[
 M_i(s)=s^{\langle i\rangle}
   :=\binom{a_i+1}{i+1}+\binom{a_{i-1}+1}{i}
                  +\cdots+\binom{a_j+1}{j+1},
 \qquad M_i(0)=0.
\]
These functions are clearly computable, nondecreasing, and satisfy \(M_i(s)\ge s\).
A sequence \((1,g_1,\ldots,g_m)\) of nonnegative integers is an
\(M\)-sequence exactly when
\begin{equation}\label{eq:macaulay}
 g_{i+1}\le M_i(g_i)\qquad(1\le i<m).
\end{equation}
This is Macaulay's numerical characterization \cite{Macaulay}, for Hilbert series of standard algebras.
The \(g\)-theorem \cite{BL,Stanley} states that the \(g\)-vectors of
simplicial \(d\)-polytopes are exactly these sequences with
\(m=\lfloor d/2\rfloor\), which in turn characterizes their face numbers.

Two consequences will be used repeatedly. First, every weakly
decreasing positive sequence \(g_1\ge\cdots\ge g_m\ge1\), preceded by
\(g_0=1\), is realizable, since \(M_i(g_i)\ge g_i\).
Second, if \(g_k=1\), all the entries \(g_i\), \(1\le i\le k\),
are positive: a zero would force every subsequent entry to vanish.

\subsection{A universal quadratic system.}

Choose a fixed computably enumerable set
\(\mathcal K\subseteq\Z_{>0}\) that is complete under %
Turing
reductions, for example a standard positive-index halting set.
We use the universal quadratic system of Mishchenko and
Treier \cite[\S4, pp.~3--4, equations~(8)--(57)]{MT}, obtained from
Jones's construction \cite{Jones}, keeping their notation. The complete system is reproduced
in Appendix~\ref{app:mt-system} for completeness.
Let \(z\) denote the tuple of the \(62\) 
unknowns listed in
\eqref{eq:partition}, in a fixed order. In particular,
\(\Gamma_{26}\) and \(\varepsilon\) below are two coordinates of \(z\).
We keep the variable names of \cite{MT}, with a few changes detailed in the Appendix; 
in (\ref{eq:universal}) we write \(n\) for their input parameter \(x\).

\begin{lemma}[Jones; Mishchenko--Treier]\label{lem:universal}
There are \(49\) fixed integral polynomials
\(Q_1,\ldots,Q_{49}\) in the \(62\) coordinates of \(z\), each of
degree at most two, such that
\begin{equation}\label{eq:universal}
 n\in\mathcal K\quad\Longleftrightarrow\quad
 \exists z\in\Z_{>0}^{62}:
 \begin{cases}
 Q_1(z)=\cdots=Q_{49}(z)=0,\\
 \Gamma_{26}-\varepsilon=n.
 \end{cases}
\end{equation}
One may take equations (8)--(56) of \cite[\S4, pp.~3--4]{MT},
after fixing their three positive universal parameters, and equation (57)
as the final input equation; see Appendix~\ref{app:mt-system}.
\end{lemma}

Thus \eqref{eq:universal} is a finite system of \(50\) simultaneous
equations in \(62\) positive integer unknowns.
The three fixed positive parameters encode \(\mathcal K\),
as explained immediately after equation~(57) of \cite[p.~4]{MT}; they
are coefficients, not variables.

Partition the set of  \(62\) unknowns into 
three sets
\(\mathcal W\), 
\(\mathcal X\), 
and \(\mathcal Y\) of sizes $24,18$ and $20$ respectively, as follows:
\begin{equation}\label{eq:partition}
\begin{aligned}
\mathcal W={}&\{\Gamma_1,\Gamma_4,\Gamma_5,\Gamma_8,\Gamma_{11},
 \Gamma_{12},\Gamma_{14},\Gamma_{16},\Gamma_{18},\Gamma_{19},
 \Gamma_{24},\Gamma_{25},\Gamma_{26},\\[-2pt]
 &\hspace{18mm}B,C_1,D,D_1,E,F,H,I,K,N,c\},\\
\mathcal X={}&\{\Gamma_2,\Gamma_6,\Gamma_9,\Gamma_{23},
 G,S,T,U,Y,\alpha,e,h,i,\ell,m,o,s,w\},\\
\mathcal Y={}&\{\Gamma_3,\Gamma_7,\Gamma_{10},\Gamma_{13},\Gamma_{15},
 \Gamma_{17},\Gamma_{20},\Gamma_{21},\Gamma_{22},\\[-2pt]
 &\hspace{18mm}\Delta,M,P,R,\varepsilon,g,\gamma,j,\lambda,\phi,t\}.
\end{aligned}
\end{equation}

\begin{lemma}[Bilinearization]\label{lem:bilinear}
Duplicate each variable in \(\mathcal W\), placing one copy in each
of the two lists \(\mathcal W\cup\mathcal X\) and
\(\mathcal W\cup\mathcal Y\). 
After imposing \(24\) linear equations equating the copies,
every quadratic monomial in \eqref{eq:universal} can be written as a
product of a variable in the first list and a variable in the second list.
The new system has a positive integer solution iff 
$n\in\mathcal K$.
\end{lemma}

\begin{proof}
Expanding the displayed equations (8)--(57) of \cite{MT} we observe that
after expansion, every square involves a variable in \(\mathcal W\), and every
quadratic monomial involving no variable in \( \mathcal W\) has one factor in \( \mathcal X \) and one in \(\mathcal Y\). Hence each quadratic
monomial can be represented using one variable from each list.
The equality of the two copies shows that the new system has a positive integral solution iff 
the original system has one, which  by Lemma~\ref{lem:universal} happens iff $n\in\mathcal K$.
\end{proof}

Thus we have \(50+24=74\) 
equations.
Every equation is a linear combination of constants, variables
from either list, and cross products of a variable from each list. Only the right-hand side of the last
input equation varies, with $n$.

\section{Isolating one face and its figure}\label{sec:selector}

The following lemma
turns products of two
integers into flag forms on polytopes.

\begin{lemma}[Face isolation]\label{lem:selector}
Let \(2\le a<b\), let \(b\) be even, and let
\(1\le k\le\lfloor a/2\rfloor\). Put \(D=a+b+1\).
Consider the following system of five affine equations on \(D\)-polytopes, involving convolutions of an $a$-form with a $b$-form:
\begin{equation}\label{eq:selector}
 \begin{split}
 1*g_{b/2}&=1,\\
 g_1*1-g_1*g_{b/2}&=0,\\
 g_k*1&=1,\\
 s_a*g_{b/2}&=0,\\
 g_k*s_b&=0.
 \end{split}
\end{equation}
(i) Then every solution $D$-polytope \(P\) has a unique nonsimplex \(a\)-face \(A\).
Both \(A\) and its figure \(P/A\) are simplicial, and \(g_k(A)=g_{b/2}(P/A)=1\).
Further, for every flag form \(L\) in dimension \(a\) vanishing on the
\(a\)-simplex, and every flag form \(N\) in dimension \(b\),
\begin{equation}\label{eq:readout}
 (L*1)(P)=L(A),\qquad
 (g_k*N)(P)=N(P/A),\qquad
 (L*N)(P)=L(A)N(P/A).
\end{equation}
(ii) Conversely, every pair of simplicial polytopes \(A,B\) of dimensions
\(a,b\), with \(g_k(A)=g_{b/2}(B)=1\), yields a solution to the system (\ref{eq:selector}), namely the $D$-polytope \(A\join B\).
\end{lemma}

\begin{proof}
(i)
By toric nonnegativity and integrality, \(1*g_{b/2}=1\) implies that exactly
one \(a\)-face \(A\) has \(g_{b/2}(P/A)=1\); all other $a$-faces $F$ have \(g_{b/2}(P/F)=0\). The second equation is therefore
\[
 \sum_{\substack{\dim F=a\\F\ne A}}g_1(F)=0.
\]
Each summand is nonnegative and equals \(f_0(F)-a-1\), so every $a$-face
\(F\ne A\) is a simplex. Since \(g_k\) for $k\ge 1$ vanishes on simplices, the third
equation gives \(g_k(A)=1\). In particular, \(A\) is not a simplex. The
last two equations become \(s_a(A)=0\) and \(s_b(P/A)=0\), proving
that \(A\) and \(P/A\) are simplicial polytopes. The identities \eqref{eq:readout}
now follow by discarding the zero contributions from all
\(a\)-faces other than $A$.

(ii) For the converse, take \(P=A\join B\). The face
\(A\join\varnothing\) has dimension \(a\) and figure \(B\).
Any other \(a\)-face has the form \(C\join E\) for  proper faces:
\(C<A\) and \(E<B\). Indeed, \(C=A\) would force \(E=\varnothing\),
and \(E=B\) is impossible because \(b>a\). Both proper faces are
simplices, with the empty face allowed, so \(C\join E\) is a simplex.
Its figure is
\[
 P/(C\join E)\cong(A/C)\join(B/E).
\]
The two factors are nonempty. Their join has even dimension \(b\);
Lemma~\ref{lem:join} gives \(g_{b/2}(P/(C\join E))=0\).
Thus only the $a$-face $A$ contributes to \(1*g_{b/2}\), and each
equation in \eqref{eq:selector} follows.
\end{proof}

\begin{corollary}[No simplicial or simple ambient solution]\label{cor:no-simp}
The system \eqref{eq:selector} has no simplicial solution and no simple
solution.
\end{corollary}

\begin{proof}
If \(P\) is simplicial, every \(a\)-face is a simplex, so \(g_k*1=0\),
contrary to \(g_k*1=1\). If \(P\) is simple, every face figure is a simplex,
so \(1*g_{b/2}=0\), contrary to \(1*g_{b/2}=1\).
\end{proof}

\section{Proof of finite-system undecidability}\label{sec:undecidable}

Fix \(D\ge177\), and choose
\begin{equation}\label{eq:dimensions}
 a=\begin{cases}86,&\text{for  }D\text{ odd},\\87,&\text{for  }D\text{ even},\end{cases}
 \qquad b=D-a-1,\qquad k=43.
\end{equation}
Then \(a<b\), \(b\) is even, \(b\ge90\),
\(\lfloor a/2\rfloor=43\), and \(b/2\ge45\).
Apply face-isolation Lemma~\ref{lem:selector} with \(k=43\).  
Its five equations give for every $D$-polytope solution $P$ a distinguished simplicial \(a\)-face \(A\) and a simplicial \(b\)-dimensional face figure \(B=P/A\), with \(g_{43}(A)=g_{b/2}(B)=1\). They will be used in the proof of Proposition~\ref{prop:reduction}.

We now define the finite systems used to prove undecidability in Theorem~\ref{thm:main}. 
In Lemma~\ref{lem:bilinear},
fix an ordering of the variables in each list, once and for all. Write these ordered lists as $x_1,\ldots,x_{42}$ for $\mathcal{W}\cup \mathcal{X}$ and
$y_1,\ldots,y_{44}$ for $\mathcal{W}\cup \mathcal{Y}$. 
These are shorthand names for the entries of the two lists obtained after duplicating the shared variables.
For each pair of permutations 
\(\pi=(\pi',\pi'')\in S_{42}\times S_{44}\),
define dimension-\(a\) forms $L_i$ and dimension-\(b\) forms $N_j$ by
\[
L_i:=g_{\pi'(i)}, \quad N_j:=g_{\pi''(j)}, \quad (i,j)\in [42]\times [44].
\]
In the bilinearized system obtained in Lemma~\ref{lem:bilinear}, with $74$ equations, substitute linear terms and quadratic terms by dimension-\(D\) forms as follows:
\[
x_i\longmapsto L_i*1,\qquad
y_j\longmapsto g_{43}*N_j,\qquad
x_i y_j\longmapsto L_i*N_j.
\]
Adjoin
the five equations \eqref{eq:selector} and denote the resulting
\(79\)-equation system by \(\mathcal S_{\pi,n}\).
Every equation is an affine integral equation in \(\fl(P)\), by
\eqref{eq:convolution}. For fixed \(D\) and \(\pi\), all coefficients of \(\mathcal S_{\pi,n}\) 
are fixed, except for the varying right-hand side coefficient \(n\).

\begin{proposition}\label{prop:reduction}
For every \(n\in\Z_{>0}\),
\[
 n\in\mathcal K
 \quad\Longleftrightarrow\quad
 \exists\pi\in S_{42}\times S_{44}:
 \mathcal S_{\pi,n}\text{ has a \(D\)-polytope solution}.
\]
\end{proposition}

\begin{proof}
Suppose first that \(P\) satisfies \(\mathcal S_{\pi,n}\). 
All the forms $L_i$ have a positive $g$-index, so they
vanish on a simplex, hence Lemma~\ref{lem:selector} applies: 
extract from it the
simplicial face \(A\) and its figure \(B=P/A\) with 
\(g_{43}(A)=g_{b/2}(B)=1\).
Now,  by (12),
evaluating the system \(\mathcal S_{\pi,n}\) at $P$ is the same as substituting
\(x_i=g_{\pi'(i)}(A)\) and \(y_j=g_{\pi''(j)}(B)\) for each $i$ and $j$. As \(g_{43}(A)=g_{b/2}(B)=1\), we have that $g_1(A),\ldots,g_{42}(A),g_1(B),\ldots,g_{44}(B)$ are all positive integers. Thus, also the system in (\ref{eq:universal}) has a positive integral solution. Hence $n\in\mathcal K$.

Conversely, suppose \(n\in\mathcal K\), and choose a positive solution
of \eqref{eq:universal}. Duplicate its shared variables $\mathcal{W}$. Sort the first
list of \(42\) values in weakly decreasing order and append \(1\).
Prepending \(g_0=1\) gives the \(g\)-vector of a simplicial
\(a\)-polytope \(A\), by the \(g\)-theorem. Independently sort the
\(44\) values in the second list and append ones from the 45th index through index
\(b/2\); this gives a simplicial \(b\)-polytope \(B\).
Choose \(\pi',\pi''\) recording these two assignments of values to variables.
As \(g_{43}(A)=g_{b/2}(B)=1\),
the join $P=A\star B$ solves \(\mathcal S_{\pi,n}\) by Lemma~\ref{lem:selector}(ii).
\end{proof}

\begin{proof}[Proof of Theorem~\ref{thm:main}]
Define the sets 
\[
 H_\pi:=\{n\in\Z_{>0}:\mathcal S_{\pi,n}\text{ is feasible}\}.
\]
Their finite union is \(\mathcal K\). If every \(H_\pi\) were decidable,
their finite union would be decidable, but \(\mathcal K\) is undecidable. Thus, at least one \(H_\pi\)
is undecidable. Namely, for this $\pi$, no algorithm can decide for each of the affine flag equation systems $S_{\pi,n}$, $n\in \Z_{>0}$, if it has a $D$-polytope solution or not.
\end{proof}

Every system \(\mathcal S_{\pi,n}\) contains the five 
equations \eqref{eq:selector}. Corollary~\ref{cor:no-simp} therefore
shows directly that none has a simplicial or simple solution.
On these particular inputs, restriction to either class is decided
by the constant answer \emph{no}. The next section establishes the more general Theorem~\ref{thm:simp} for these subclasses of polytopes.

\section{Decidability for simplicial polytopes}\label{sec:simplicial}

In this section we prove Theorem~\ref{thm:simp}. 

\subsection{From flag constraints to a rational polyhedron in the $g$-orthant}

Let \(P\) be a simplicial $D$-polytope, and let
\(S=\{s_1<\cdots<s_r\}\ne\varnothing\). Counting chains inside their
unique maximal face gives
\begin{equation}\label{eq:simpflags}
 f_S(P)=f_{s_r}(P)
       \prod_{j=1}^{r-1}\binom{s_{j+1}+1}{s_j+1}.
\end{equation}
The empty product for \(r=1\) is one. 
Each face number is a linear combination of $g$-numbers; explicitly:
\begin{equation}\label{eq:gtof}
 \begin{split}
 h_i&=1+\sum_{j=1}^{\min\{i,D-i\}}g_j
       \quad(0\le i\le D),\\
 f_{k-1}&=\sum_{i=0}^k\binom{D-i}{D-k}h_i
       \quad(0\le k\le D).
 \end{split}
\end{equation}
Here \(f_{-1}=1\), $g_0=1$. Thus, every flag number is an affine integral function
of \(g_1,\ldots,g_{\lfloor D/2\rfloor}\). Hence, the prescribed system $X$ of equations and inequalities on the flag numbers defines 
a rational polyhedron in the $g$-orthant, denoted 
\[
 C=C(X)\subseteq\R_{\ge0}^{ \lfloor D/2\rfloor }.
\]
By the \(g\)-theorem, a polytope satisfying the system $X$ exists precisely when \(C\)
contains an integer point satisfying \eqref{eq:macaulay}.

\subsection{An algorithm for the Macaulay inequalities}

We first note the growth estimate needed in the algorithm.

\begin{lemma}\label{lem:growth}
For every fixed \(i\ge1\),
\[
 \frac{M_i(s)}s\longrightarrow\infty\qquad(s\longrightarrow\infty).
\]
Moreover
\(T_i(c):=\min\{s\in\Z_{\ge0}:M_i(s)\ge c\}\)
is computable for every \(c\in\Z_{\ge0}\).
\end{lemma}

\begin{proof}
For \(s\ge1\), let \(k\) be the unique integer satisfying \(\binom{k}{i}\le s<\binom{k+1}{i}\).
The leading term in the binomial expansion of $s$ gives
\(M_i(s)\ge\binom{k+1}{i+1}\). Therefore
\[
 \frac{M_i(s)}s>
 \frac{\binom{k+1}{i+1}}{\binom{k+1}{i}}
 =\frac{k+1-i}{i+1}\longrightarrow\infty
 \qquad(s\longrightarrow\infty).
\]
Since the function \(M_i\) is computable, nondecreasing, and \(M_i(s)\ge s\),
the minimum defining \(T_i(c)\) can be found by a finite search
over \(0,1,2,\ldots,c\). 
\end{proof}

\begin{lemma}[Affine feasibility for \(M\)-sequences]\label{lem:algorithm}
Given \(m\ge0\) and a rational polyhedron
\(C\subseteq\R_{\ge0}^{m}\), one can decide whether there exists a vector
\(g\in C\cap\Z^m\) satisfying
\(g_{i+1}\le M_i(g_i)\) for all \(1\le i<m\).
\end{lemma}

\begin{proof}
We give an algorithm by induction on \(m\). Integer linear feasibility
first decides whether \(C\cap\Z^m\) is empty; see, for example,
\cite{Lenstra}. If empty, return \emph{no}. For \(m=0\), return
\emph{yes} after this test.

For $m\ge 1$, for each \(j=1,\ldots,m\) the algorithm 
solves the linear program of finding 
\[
\quad \max\{g_j:g\in C\}.\quad
\]
It determines whether this objective function is unbounded or has a finite rational maximum \(r_j\).
The algorithm branches according to the following two alternatives: (i) all \(m\) objective functions are unbounded, or (ii) for some $j$ the objective function has a finite maximum \(r_j\).

\textbf{Case (i)} 
Suppose every coordinate is unbounded above on \(C\). %
The rational recession cone
\[R=\rec(C) :=
\{u\in\mathbb R^m:
x+tu\in C\text{ for every }x\in C\text{ and every }t\ge0\}
\] 
is contained in
\(\R_{\ge0}^{m}\), because \(C\) is contained in that orthant.
Unboundedness of coordinate \(j\) implies the existence of a rational vector
\(w^{(j)}\in R\) with a positive $j$th coordinate \(w^{(j)}_j>0\); the other coordinates are nonnegative. A rational linear
programming algorithm finds such a direction 
$w^{(j)}$ 
by imposing the homogeneous
recession 
inequalities and the additional inequality \(w_j\ge1\).
Summing these directions $\sum_{1\le j\le m}w^{(j)}$ and clearing denominators computes a positive vector
\[
 w\in R\cap\Z_{>0}^{m}.
\]
Recall an integer feasible point \(z\in C\) from the initial integer-linear-feasibility step.
For every integer \(t\ge0\),
\(z+tw\in C\cap\Z^m\), as $w\in R$. For \(1\le i<m\), the ratio
\[
 \frac{z_{i+1}+tw_{i+1}}{z_i+tw_i}
\]
has a finite limit, whereas
\(M_i(z_i+tw_i)/(z_i+tw_i)\) tends to infinity by
Lemma~\ref{lem:growth}. Thus, all the Macaulay inequalities hold for
sufficiently large \(t\). Hence the algorithm returns \emph{yes} in this case.
One can also find a witnessing Macaulay sequence by testing successive \(t\).

\textbf{Case (ii)} 
Otherwise, some coordinate \(g_j\) is bounded above on \(C\).
Linear programming supplies the integer upper bound \(U_j:=\lceil r_j\rceil  \ge0\).
Define for $j\le i<m$:
\[
 U_{i+1}=M_i(U_i)
\]
Every desired solution then has \(0\le g_i\le U_i\) for \(j\le i\le m\).
Enumerate the finitely many suffixes
\(c=(c_j,\ldots,c_m)\) in these ranges, namely $0\le c_i\le U_i$, which additionally satisfy the
Macaulay inequalities $c_{i+1}\le M_i(c_i)$. For each such suffix $c$ separately, substitute it in the
defining equations and inequalities of \(C\), to obtain a system $Y(c)$. If \(j>1\), the 
condition
\[
 c_j\le M_{j-1}(g_{j-1})
\]
is equivalent to the linear lower bound
\(g_{j-1}\ge T_{j-1}(c_j)\), and our algorithm computes $ T_{j-1}(c_j)$ by Lemma~\ref{lem:growth}. Add that inequality to the system $Y(c)$.
This gives a rational polyhedron in the first \(j-1\) nonnegative
coordinates. Apply the inductive algorithm to it.

Return \emph{yes} if one branch succeeds, and \emph{no} otherwise.
Every branching is finite and every recursive call has strictly
fewer coordinates. The construction preserves exactly the possible
\(M\)-sequences, proving termination and correctness of the algorithm.
\end{proof}

\begin{proof}[Proof of Theorem~\ref{thm:simp}]
Given $D$ and a finite system $X$ of affine rational equations and inequalities in the flag numbers $(f_S)_{S\subseteq [0,D-1]}$, the algorithm first
applies \eqref{eq:simpflags}--\eqref{eq:gtof} to obtain an equivalent system $Y$ defining the rational polyhedron  $C=C(X)\subseteq \R_{\ge0}^{\lfloor D/2\rfloor}$: the inequalities $g_i\ge 0$ were added to the system, however they hold for all simplicial polytopes by the $g$-theorem, hence a simplicial $D$-polytope solves $X$ iff it solves $Y$, namely 
$\fl(P)$ satisfies $X$ iff $(g_1(P),\ldots,g_{\lfloor D/2 \rfloor}(P))$ lies in $C(X)$.

Next, the algorithm utilizes Lemma~\ref{lem:algorithm} to decide whether $C(X)$ contains a Macaulay sequence; it contains one iff $X$ has a simplicial $D$-polytope solution $P$. Furthermore, when a solution exists, a polytope $P$ realizing it can be constructed using the Billera-Lee construction~\cite{BL}.

Polarity sends simple polytopes
to simplicial ones and permutes flag coordinates by
$S\longmapsto\{D-1-s:s\in S\}$.
Therefore, permute and use the same algorithm for simple polytopes.
\end{proof}

\section{Concluding remarks
}\label{sec:questions}
First, Theorem~\ref{thm:main} is likely not optimal in various aspects, for example w.r.t. the size of the systems needed to show undecidability. More importantly:
\begin{problem}[Minimal dimension]\label{prob:dim}
What is the smallest dimension $D_0$ in which finite affine-system feasibility of flag vectors of general polytopes is undecidable? 
\end{problem}
Theorem~\ref{thm:main} 
gives \(D_0\le 177\). Steinitz theorem~\cite{Steinitz} gives $D_0\ge 4$:
\begin{proposition}\label{prop:low}
For \(D\le3\), feasibility of a finite system of affine equalities and inequalities,  for arbitrary
convex \(D\)-polytopes, is decidable.
\end{proposition}

\begin{proof}
In dimensions zero and one there is one combinatorial type.
For polygons, every flag number is an affine function of the number
of vertices \(n\ge3\). In dimension three, Steinitz 
\cite{Steinitz,SZ} characterizes the $f$-vectors being  exactly the integer triples \((f_{0},f_{1},f_{2})\) with
\[
 f_{0}-f_{1}+f_{2}=2,\qquad f_{0}\le2f_{2}-4,\qquad f_{2}\le2f_{0}-4.
\]
The three flag numbers $f_S$ with $|S|=2$ are equal to \(2f_{1}\), and the full flag number $f_{\{0,1,2\}}$
equals \(4f_1\). Hence the problem reduces to integer linear feasibility.
\end{proof}

\begin{problem}[Monotonicity]
Does undecidability in dimension $D$ imply undecidability in dimension $D+1$, for 
finite affine-system feasibility of flag vectors of general polytopes?
\end{problem}
The same is open for feasibility of affine systems of ordinary face numbers of polytopes, where we even do not know if undecidability ever occurs.
\begin{problem}[$f$-vector affine feasibility]\label{prob:f-feasibility}
Does there exist $D\ge 4$ for which 
finite affine-system feasibility of $f$-vectors of general polytopes is undecidable? 
\end{problem}

\begin{problem}[Colored and balanced data]
Same as Problem~\ref{prob:f-feasibility}
but for flag $f$-vectors of balanced simplicial $D$-polytopes, counting faces according to the color set of the vertices in that face. 
\end{problem}
We expect that undecidability occurs in this problem. 
Recently we showed that deciding membership in the set of flag $f$-vectors of balanced $D$-polytopes is at least as hard as Divisor, and expect it is NP-hard, for every $D\ge 4$ \cite{N-BalancedDraft}.

We have not analyzed the running time
of the decision algorithm in the proof of Theorem~\ref{thm:simp}, and this algorithm may not be optimal.
\begin{problem}[Complexity in the decidable cases of Theorem~\ref{thm:simp}]
For a fixed dimension $D$, what is the complexity class of deciding affine-system feasibility of flag vectors of 
simplicial $D$-polytopes?
\end{problem}

\textbf{Acknowledgments.}
I thank Sasha Barvinok, Gil Kalai and Igor Pak for helpful discussions of these problems along the years. I also thank the MIT math department for their hospitality.  

\textbf{Use of AI.}
ChatGPT Pro was used for proof discovery, initial writing and proofreading of the final version.

\appendix
\section{The universal quadratic system of Mishchenko and Treier}
\label{app:mt-system}

For completeness, we give the complete system used in
Lemma~\ref{lem:universal}. It is the system of Mishchenko and Treier
\cite[\S4, pp.~3--4, equations~(8)--(57)]{MT}, obtained there from
Jones's universal system \cite{Jones}. We keep the variable and parameter names and equation numbers \textup{(MT8)}--\textup{(MT57)} of \cite{MT}, except the changes we mentioned in the text: 
we use the parameter $n$ instead of $x$ in (MT57), the variable $\ell$ instead of $l$ in (MT32),(MT33),(MT35) and (MT36), and the parameters \(\bar z,\bar y,\bar u\) for their three
fixed positive integer parameters appearing as black squares indexed by \(z,y,u\), respectively.

The \(62\) unknowns are
\[
\begin{gathered}
 \Gamma_1,\ldots,\Gamma_{26},\\
 B,C_1,D,D_1,E,F,G,H,I,K,M,N,P,R,S,T,U,Y,\\
 \alpha,c,\Delta,e,\varepsilon,g,\gamma,h,i,j,\lambda,\ell,m,o,\phi,s,t,w.
\end{gathered}
\]
All of them range over \(\mathbb Z_{>0}\). 
The parameters (not variables!) \(\bar z,\bar y,\bar u\) encode the chosen computably enumerable set and are held fixed
throughout the construction; 
\(n\) is the only varying
input. 

\begingroup
\allowdisplaybreaks[3]
\begin{gather}
 \Gamma_1=\Gamma_{26}^{2},
   \tag{MT8}\label{eq:MT8}\\
 \Gamma_2=MU,
   \tag{MT9}\label{eq:MT9}\\
 \Gamma_3=B(2\Gamma_{23}-B)-1,
   \tag{MT10}\label{eq:MT10}\\
 \Gamma_4=\Gamma_{23}C_1,
   \tag{MT11}\label{eq:MT11}\\
 \Gamma_5=c^{2},
   \tag{MT12}\label{eq:MT12}\\
 \Gamma_6=\Gamma_5^{2},
   \tag{MT13}\label{eq:MT13}\\
 \Gamma_8=\Gamma_{24}^{2},
   \tag{MT14}\label{eq:MT14}\\
 \Gamma_9=\lambda B,
   \tag{MT15}\label{eq:MT15}\\
 \Gamma_{10}=GH,
   \tag{MT16}\label{eq:MT16}\\
 \Gamma_{11}=F^{2},
   \tag{MT17}\label{eq:MT17}\\
 \Gamma_{12}=\Gamma_{23}E,
   \tag{MT18}\label{eq:MT18}\\
 \Gamma_{13}=\Gamma_{25}^{2},
   \tag{MT19}\label{eq:MT19}\\
 \Gamma_{14}=\Gamma_{23}\Gamma_{25},
   \tag{MT20}\label{eq:MT20}\\
 \Gamma_{15}=N^{2},
   \tag{MT21}\label{eq:MT21}\\
 \Gamma_{16}=YK,
   \tag{MT22}\label{eq:MT22}\\
 \Gamma_{18}=PK,
   \tag{MT23}\label{eq:MT23}\\
 \Gamma_{20}=\Gamma_8\Gamma_{24},
   \tag{MT24}\label{eq:MT24}\\
 \Gamma_{21}=\Gamma_8^{2},
   \tag{MT25}\label{eq:MT25}\\
 \Gamma_{22}=\Gamma_6\Gamma_{20},
   \tag{MT26}\label{eq:MT26}\\
 B=2\Gamma_1^{2}(2\bar z)^{5^{59}+1},
   \tag{MT27}\label{eq:MT27}\\
 D_1=\Gamma_{24}+C_1(\Gamma_{23}-B)+\alpha\Gamma_3,
   \tag{MT28}\label{eq:MT28}\\
 (\Gamma_4-C_1)(\Gamma_4+C_1)+1=D_1^{2},
   \tag{MT29}\label{eq:MT29}\\
 C_1=5^{59}+\Delta(\Gamma_{23}-1),
   \tag{MT30}\label{eq:MT30}\\
 c=1+(\Gamma_{26}-\varepsilon)B+g,
   \tag{MT31}\label{eq:MT31}\\
 e+2\bar z\Gamma_{26}\ell+2\bar zB\Gamma_6+\Gamma_7
   =2\bar z\Gamma_{24},
   \tag{MT32}\label{eq:MT32}\\
 \ell=\bar u+t(B-2\bar z),
   \tag{MT33}\label{eq:MT33}\\
 e=\bar y+m(B-2\bar z),
   \tag{MT34}\label{eq:MT34}\\
 \begin{aligned}
 S&=g-4\bar z^{2}\Gamma_{22}+\ell\Gamma_{24}
       +e(\Gamma_8+4\bar z\Gamma_{22})\\
  &\qquad+2\bar z\Gamma_9(-2\bar z\Gamma_{22}+\Gamma_{20}+\Gamma_{21})
 \end{aligned}
   \tag{MT35}\label{eq:MT35}\\
 \begin{aligned}
 T&=\Gamma_{24}-1-(\Gamma_{26}-1)\ell
       +(\Gamma_9-2\lambda\bar z)(\Gamma_{24}+\Gamma_8)\\
  &\qquad+2\bar z(B-2)\Gamma_{21}
 \end{aligned}
   \tag{MT36}\label{eq:MT36}\\
 N=16\bar z\Gamma_{20}\Gamma_8,
   \tag{MT37}\label{eq:MT37}\\
 R=S(\Gamma_{15}-N)+(T+1)(\Gamma_{15}-1),
   \tag{MT38}\label{eq:MT38}\\
 P=2M\Gamma_2,
   \tag{MT39}\label{eq:MT39}\\
 (K-\Gamma_{18})(K+\Gamma_{18})+\Gamma_{19}^{2}=1,
   \tag{MT40}\label{eq:MT40}\\
 (2\Gamma_{25}-2\Gamma_{16}-K)(2\Gamma_{25}-2\Gamma_{16}+K)
       +\Gamma_{17}=0,
   \tag{MT41}\label{eq:MT41}\\
 K=R+1+h(P-1),
   \tag{MT42}\label{eq:MT42}\\
 M=RY,
   \tag{MT43}\label{eq:MT43}\\
 U=\Gamma_{15}w,
   \tag{MT44}\label{eq:MT44}\\
 Y=\Gamma_{15}s,
   \tag{MT45}\label{eq:MT45}\\
 D=-2\Gamma_{25}-5\gamma+\Gamma_{26}w
       +\Gamma_{23}(\Gamma_{25}+4\gamma),
   \tag{MT46}\label{eq:MT46}\\
 I=D+oF,
   \tag{MT47}\label{eq:MT47}\\
 (D-\Gamma_{14})(D+\Gamma_{14})+\Gamma_{13}=1,
   \tag{MT48}\label{eq:MT48}\\
 E=i\Gamma_{13}+1,
   \tag{MT49}\label{eq:MT49}\\
 (\Gamma_{12}-E)(\Gamma_{12}+E)-\Gamma_{11}+1=0,
   \tag{MT50}\label{eq:MT50}\\
 G=\Gamma_{23}+\Gamma_{11}(\Gamma_{11}-\Gamma_{23}),
   \tag{MT51}\label{eq:MT51}\\
 H=2R+1+j\Gamma_{25},
   \tag{MT52}\label{eq:MT52}\\
 I^{2}+H(H-\Gamma_{10})=1,
   \tag{MT53}\label{eq:MT53}\\
 \Gamma_{23}=\Gamma_2+M,
   \tag{MT54}\label{eq:MT54}\\
 \Gamma_{24}=1+\Gamma_9-\lambda,
   \tag{MT55}\label{eq:MT55}\\
 \Gamma_{25}=2R+1+C_1+\phi,
   \tag{MT56}\label{eq:MT56}\\
 \Gamma_{26}=\varepsilon+n.
   \tag{MT57}\label{eq:MT57}
\end{gather}
\endgroup

The large power in \eqref{eq:MT27} is a fixed integer coefficient:
its exponent is \(5^{59}+1\), and \(\bar z\) is fixed. Thus every
equation has total degree at most two in the \(62\) unknowns. Only
\eqref{eq:MT57} contains the input \(n\). More precisely, the
polynomial \(Q_r\) in Lemma~\ref{lem:universal} may be taken to be
the left-hand side minus the right-hand side of (MT \(r+7\)),
for \(1\le r\le49\); the remaining equation is
\(\Gamma_{26}-\varepsilon=n\).

\end{document}